\documentclass[12pt,a4paper]{article}
\usepackage[T1]{fontenc}
\usepackage[utf8]{inputenc}
\usepackage{lmodern}
\usepackage[a4paper,margin=25mm]{geometry}
\usepackage{amsmath,amssymb,amsthm}
\usepackage{microtype}
\usepackage{tikz}
\usetikzlibrary{backgrounds,calc,arrows.meta,positioning}
\usepackage{booktabs}
\usepackage{float}
\usepackage{placeins}
\usepackage{xcolor}
\usepackage[numbers,sort&compress]{natbib}
\usepackage[hidelinks]{hyperref}
\hypersetup{
  pdftitle={Simple Quotients and Spanning-Tree Enumeration in [k]-Roman Domination of Toroidal Grids},
  pdfauthor={Simon Brezovnik and Janez Zerovnik},
  pdfkeywords={Roman domination, efficient domination, toroidal grids, spanning trees}
}
\newtheorem{theorem}{Theorem}[section]
\newtheorem{proposition}[theorem]{Proposition}
\newtheorem{lemma}[theorem]{Lemma}
\newtheorem{corollary}[theorem]{Corollary}

\theoremstyle{definition}
\newtheorem{definition}[theorem]{Definition}
\newtheorem{example}[theorem]{Example}
\theoremstyle{remark}

\newenvironment{exampleunnumbered}{\par\medskip\noindent\textit{Example. }\ignorespaces}{\par\medskip}

\newenvironment{definitionunnumbered}{\par\medskip\noindent\textbf{Definition. }\ignorespaces}{\par\medskip}
\newcommand{\gk}{\gamma_{[k]R}}
\newcommand{\Z}{\mathbb{Z}}
\newcommand{\AN}{\operatorname{AN}}

\title{Simple Quotients and Spanning-Tree Enumeration
in $[k]$-Roman Domination of Toroidal Grids}
\author{Simon Brezovnik$^{1,2,3}$ \and Janez \v{Z}erovnik$^{1,4}$}
\date{}

\begin{document}
\maketitle
\vspace{-2em}
\begin{center}
\small
$^{1}$Faculty of Mechanical Engineering, University of Ljubljana, Ljubljana, Slovenia\\
$^{2}$Faculty of Mathematics and Physics, University of Ljubljana, Ljubljana, Slovenia\\
$^{3}$Institute of Mathematics, Physics and Mechanics, Ljubljana, Slovenia\\
$^{4}$Rudolfovo -- Science and Technology Centre, Novo mesto, Slovenia\\[4pt]
\href{mailto:simon.brezovnik@fs.uni-lj.si}{\texttt{simon.brezovnik@fs.uni-lj.si}} (corresponding author)\\
\href{mailto:janez.zerovnik@fs.uni-lj.si}{\texttt{janez.zerovnik@fs.uni-lj.si}}
\end{center}

\begin{abstract}

We study $[k]$-Roman domination in Cartesian products of cycles and
spanning subgraphs that preserve the exact domination number. Modular
efficient dominating sets yield exact values for compatible
multidimensional tori and provide spanning star forests whose
retention preserves the optimum under edge deletion. Known modular and group-theoretic
constructions also apply to certain cycle lengths that are not divisible
by $2d+1$. We give a group-theoretic formulation of these known
constructions and characterize efficient domination in
four-dimensional tori with arbitrary cycle lengths. We establish a stability bound for arbitrary edge deletions
in regular graphs admitting a partition into efficient dominating
sets. The result applies to compatible tori and Hamming graphs;
local repair arguments also give upper bounds for rectangular grids
and tori with incompatible cycle lengths.
We then enumerate spanning trees containing a prescribed
optimality-preserving star forest. For $C_{5a}\square C_{5b}$,
contracting the stars produces a connected four-regular abelian
Cayley graph, each of whose quotient edges represents three edges
of the original torus. We determine its lattice presentation and
invariant factors and obtain a circulant representation when
$\gcd(a,b)=1$. This structure reduces the exact count of protected
spanning trees to the tree number of the quotient. When $a=1$,
the quotient is the square of a cycle, yielding an explicit Fibonacci
formula. The enumerated trees form a specified protected family,
not necessarily all spanning trees with the optimal domination number.
\end{abstract}

\noindent\textbf{Keywords:}
$[k]$-Roman domination; efficient domination; Cartesian product; toroidal grid;
edge deletion; Cayley graph; spanning tree.

\medskip
\noindent\textbf{Mathematics Subject Classification (2020):}
05C69, 05C76, 05C25.

\section{Introduction}\label{sec:introduction}

The study of domination in graphs is concerned with
selecting vertices that provide protection or coverage
through their neighborhoods. Roman domination and its
generalizations extend this idea by assigning different
levels of protection to vertices, leading to a variety
of domination parameters. Among them, $[k]$-Roman
domination provides a common framework that includes
Roman and double Roman domination as special cases
\cite{Khalili2023,Valenzuela2024}.
Determining the corresponding domination numbers remains
an interesting problem even for graph families with
highly regular structures.

Cartesian products of cycles are particularly suitable
for such investigations. Their uniform local structure
and cyclic coordinates allow periodic constructions,
while the interaction between different coordinates
makes the domination problem nontrivial. Domination
in these products has been studied from several
perspectives, including ordinary domination
\cite{KlavzarSeifter1995}, Roman domination
\cite{PavlicZerovnik2012}, and, more recently,
$[k]$-Roman domination in cylindrical grids
\cite{BrezovnikZerovnik2026a,BrezovnikZerovnikFurther2026,
BrezovnikZerovnikAxioms}.
An important role in such constructions is played by
efficient dominating sets, whose closed neighborhoods
partition the vertex set. For products of cycles, these
sets are closely related to perfect codes in the Lee
metric and to modular constructions studied in
\cite{GolombWelch1970,HatamiHatami2007}, including the cyclic torus
partitions of Dejter~\cite{Dejter2008} and group-theoretic
linear constructions of AlBdaiwi, Hor\'ak and Milazzo~\cite{AlBdaiwiHorakMilazzo2009}.
Masters, Stout, and Van Wieren characterized the existence
of efficient dominating sets when $2d+1$ is prime
\cite[Proposition~5.12]{MastersStoutVanWieren1996}.
For equal-length products of cycles, a characterization
without a linearity assumption is given by
Abiad, Neri, and Reijnders
\cite[Theorem~37]{AbiadNeriReijnders2025}.
These results provide context for the four-dimensional
mixed-length case considered below.

An efficient dominating set provides more than an
optimal labeling. In a regular graph, assigning
value $k+1$ to its vertices and zero elsewhere attains
the regularity-based lower bound for $[k]$-Roman
domination. Moreover, the edges joining the vertices
of the dominating set to their neighbors form a
spanning forest of disjoint stars. As long as these
edges are retained, all other edges may be deleted
without changing the domination number. This naturally
raises the question of how much of the original graph
is actually needed to preserve its
$[k]$-Roman domination number. In particular, can
the graph be reduced to a spanning tree while
retaining the same value?

The existence of such spanning trees leads to a
further question: how many different spanning trees
preserve the optimum? Rather than constructing them
individually, we approach this problem by contracting
the stars determined by an efficient dominating set.
The contraction produces a smaller multigraph, where
parallel edges record the different ways of connecting
the original stars. Spanning trees of this quotient
can then be lifted to spanning trees of the original
graph. This provides a natural connection between
efficient domination, graph contractions, and
spanning-tree enumeration.

For the toroidal grids $C_{5a}\square C_{5b}$,
the resulting quotient has a particularly useful
algebraic structure. We show that it is a four-regular
abelian Cayley graph and determine its underlying
translation group. When $\gcd(a,b)=1$, the quotient
admits a circulant representation. In the special
case $a=1$, it becomes the square of a cycle,
allowing the number of spanning trees containing
a prescribed star forest to be expressed explicitly
in terms of Fibonacci numbers. Thus the structural
description of the quotient leads directly to an
exact enumeration of a family of spanning trees
that preserve the original domination number.

There is also a complementary aspect of the problem.
Preserving the edges of one fixed star forest allows
many deletions, but imposes restrictions on which
edges may be removed. It is therefore natural to ask
what happens when edges are deleted arbitrarily.
We show that a partition into efficient dominating
sets provides a general stability principle for
$[k]$-Roman domination. This extends the analysis
beyond Cartesian products of cycles and applies,
in particular, to Hamming graphs arising from
perfect codes. For products of paths and cycles
where the modular construction is not compatible
with the boundary conditions, a local repair
argument provides upper bounds even in the
absence of an efficient dominating set.

We also characterize efficient domination in four-dimensional tori
with arbitrary cycle lengths: an efficient dominating set exists
if and only if all four cycle lengths are divisible by three.
A proof based on rational linear algebra is given in
Theorem~\ref{thm:four-dimensional-characterization}.
Furthermore, Theorem~\ref{thm:connected-exact} shows that a
connected regular graph admitting an efficient dominating set
has a connected spanning subgraph of every admissible size,
including a spanning tree, with the same $[k]$-Roman domination
number.

Our main stability and enumeration results are summarized in the
following two theorems. Recall that an efficient dominating set
is a set of vertices whose closed neighborhoods partition the
vertex set. The first theorem gives a quantitative bound on the
effect of arbitrary edge deletions.

\begin{theorem}\label{thm:intro-stability}
Let $k,r\ge1$ and let $G$ be an $r$-regular graph of order $N$
whose vertex set can be partitioned into $r+1$ efficient dominating
sets. For every $S\subseteq E(G)$ with $|S|=s$,
\[
\frac{(k+1)N}{r+1}\le\gk(G-S)
\le\frac{(k+1)N}{r+1}+k\left\lfloor\frac{2s}{r+1}\right\rfloor.
\]
In particular, $\gk(G-S)=\gk(G)$ whenever
$s\le\lfloor r/2\rfloor$.
\end{theorem}

The proof is given in Theorem~\ref{thm:arbitrary-deletions}.
Applications to abelian Cayley graphs, tori and Hamming graphs
are discussed in Section~\ref{subsec:stability-applications}.
For arbitrary Cartesian products of paths and cycles, even when
no compatible modular construction is available, we derive
explicit upper bounds in Theorem~\ref{thm:boundary-repair}.
The bounds also accommodate further edge deletions, as shown
in~\eqref{eq:boundary-plus-deletions}.

The second theorem describes the structure of the simple
quotients arising from the modular efficient dominating sets
in two-dimensional tori and gives exact counts of the spanning
trees containing the corresponding star forest.

\begin{theorem}\label{thm:intro-quotient}
Let $a,b\ge1$, $T=C_{5a}\square C_{5b}$, and
\[
D=\{(x,y)\in\Z_{5a}\times\Z_{5b}:x+2y\equiv0\pmod5\}.
\]
Let $E_D$ be the set of edges incident with $D$, and let $Q_{5a,5b}$
be the simple graph obtained by contracting the stars of the
spanning forest $(V(T),E_D)$ and suppressing parallel edges.
Put $g=\gcd(a,b)$ and
$M_{a,b}=\left(\begin{smallmatrix}2a&-b\\a&2b\end{smallmatrix}\right)$.
Then $Q_{5a,5b}$ is a connected $4$-regular Cayley graph with
\[
Q_{5a,5b}\cong\operatorname{Cay}\left(\Z^2/M_{a,b}\Z^2,
\{\pm(1,0),\pm(0,1)\}\right),
\]
where $\Z^2/M_{a,b}\Z^2\cong\Z_g\times\Z_{5ab/g}$.
Each quotient edge corresponds to exactly three edges of $T$.
The number of spanning trees of $T$ containing $E_D$ is
\[
3^{5ab-1}\tau(Q_{5a,5b}),
\]
where $\tau(Q)$ denotes the number of spanning trees of $Q$.
In particular, when $a=1$, this number is
\[
3^{5b-1}(5b)F_{5b}^{\,2},
\]
where $F_n$ denotes the $n$th Fibonacci number.
Every spanning tree $H$ counted in this way satisfies
$\gk(H)=5ab(k+1)$ for every $k\ge1$.
\end{theorem}

The paper is organized as follows.
Section~\ref{sec:preliminaries} introduces the
necessary terminology and establishes the notation
for efficient domination, Cartesian products,
Cayley graphs, and simple quotients.
In Section~\ref{sec:codes-robust}, we begin with
modular efficient dominating sets in Cartesian
products of cycles and obtain exact $[k]$-Roman
domination numbers. We also establish a complete
existence criterion for efficient dominating sets in
four-dimensional tori, allowing arbitrary cycle lengths. We then investigate the
preservation of these values under edge deletion.
The resulting stability theorem applies to general
regular graphs admitting a suitable partition into
efficient dominating sets, with consequences for
toroidal grids, Hamming graphs, and related
families. The section concludes with upper bounds
for rectangular grids and tori that do not satisfy
the modular compatibility conditions.

Section~\ref{sec:quotients} turns from the
existence of optimum-preserving spanning trees
to their enumeration. We first establish a
general counting formula based on star contraction.
For two-dimensional toroidal grids, we identify
the quotient graph, determine its algebraic
structure, and obtain circulant representations
for an infinite family. These results lead to
an exact count of spanning trees containing a
prescribed star forest, including an explicit
Fibonacci formula for $C_5\square C_{5b}$.
Finally, Section~\ref{sec:conclusion} summarizes
the main conclusions and discusses possible
directions for further investigation.

\section{Preliminaries}\label{sec:preliminaries}

Throughout the paper, all graphs are finite, simple, and
undirected, unless explicitly stated otherwise. For a vertex
$v\in V(G)$, let $N_G(v)$ and $N_G[v]=N_G(v)\cup\{v\}$
denote its open and closed neighborhoods, respectively.
For $D\subseteq V(G)$, we write
\[
N_G[D]=\bigcup_{v\in D}N_G[v].
\]
A spanning subgraph $H$ of $G$ has the same vertex set as
$G$ and satisfies $E(H)\subseteq E(G)$.

We first recall the definition of $[k]$-Roman domination.

\begin{definition}[\cite{Ahangar2021,Khalili2023}]
Let $k\geq 1$. A function
$f:V(G)\to\{0,1,\ldots,k+1\}$ is a
\emph{$[k]$-Roman dominating function}
($[k]$-RDF) if every vertex $v\in V(G)$
with $f(v)<k$ satisfies
\begin{equation}\label{eq:rdf-condition}
\sum_{u\in N_G[v]}f(u)
\geq k+|\AN_f(v)|,
\end{equation}
where
\[
\AN_f(v)=\{u\in N_G(v):f(u)>0\}.
\]
The \emph{weight} of $f$ is
$w(f)=\sum_{v\in V(G)}f(v)$, and the
\emph{$[k]$-Roman domination number} of $G$ is
\[
\gk(G)=\min\{w(f):f\text{ is a }[k]\text{-RDF of }G\}.
\]
\end{definition}

When the function $f$ is clear from the context,
we write $\AN(v)$ instead of $\AN_f(v)$.

An important role in our constructions is played
by efficient dominating sets.

\begin{definitionunnumbered}
A set $D\subseteq V(G)$ is an
\emph{efficient dominating set} if
\[
|N_G[v]\cap D|=1
\qquad\text{for every }v\in V(G).
\]
Equivalently, the closed neighborhoods of the
vertices of $D$ form a partition of $V(G)$.
\end{definitionunnumbered}

This notion is also known as a perfect code in a
graph. It is stronger than the convention for
\emph{perfect domination} used in
\cite{Cockayne1993}, where the uniqueness condition
is imposed only on vertices outside the dominating
set. Since terminology varies in the literature
\cite{Bange1988,LivingstonStout1990,HatamiHatami2007},
we consistently use the term
\emph{efficient domination}.

The main graph families considered in this paper
are Cartesian products of cycles. Recall that the
Cartesian product $G_1\square G_2$ has vertex set
$V(G_1)\times V(G_2)$, where two vertices are
adjacent if they agree in one coordinate and their
other coordinates are adjacent in the corresponding
factor.

Let $C_m$ denote the cycle of length $m\geq 3$.
For
\[
T=C_{m_1}\square\cdots\square C_{m_d},
\]
we identify the vertex set with
\[
V(T)=\mathbb Z_{m_1}\times\cdots\times
\mathbb Z_{m_d}.
\]
Thus each vertex is represented by a coordinate
vector $x=(x_1,\ldots,x_d)$, and its neighbors
are the vertices $x\pm e_i$, where $e_i$ is the
$i$th coordinate unit vector and all coordinates
are taken modulo the corresponding cycle lengths.
In particular,
\[
|V(T)|=\prod_{i=1}^d m_i,
\]
and $T$ is $2d$-regular.

To study spanning trees that preserve the
$[k]$-Roman domination number, we use star
forests arising from efficient dominating sets.

Let $G$ be a graph with an efficient dominating
set $D$, and let $E_D$ be the set of all edges
incident with vertices of $D$. Since every vertex
outside $D$ has exactly one neighbor in $D$,
the edges in $E_D$ form a spanning forest of
disjoint stars, each centered at a vertex of $D$.

Contracting each of these stars to a single
vertex and deleting loops produces a multigraph,
in which edges joining the same two stars become
parallel edges. 
The \emph{simple quotient} $Q$ is the graph whose
vertices correspond to the contracted stars, with
two vertices adjacent if and only if at least one edge of $G$
joins the corresponding stars.
 For each $e\in E(Q)$, we denote
by $\mu(e)$ the number of corresponding edges
in the original graph $G$.

For a connected graph or multigraph $Q$, let
$\tau(Q)$ denote its number of spanning trees,
where parallel edges are counted as distinct.

\begin{figure}[H]
\centering
\begin{tikzpicture}[line width=1.1pt,scale=0.80, every node/.style={font=\scriptsize}]
\foreach \x in {0,1,2} {\foreach \y in {0,1,2} {
\node[circle,draw=black,line width=1.1pt,fill=white,minimum size=5.4mm,
inner sep=0pt] (n\x\y) at (1.5*\x,1.2*\y) {$(\x,\y)$};
}}
\foreach \y in {0,1,2} {
\draw (n0\y)--(n1\y)--(n2\y);
\draw[black,densely dashed,bend left=32] (n0\y) to (n2\y);
}
\foreach \x in {0,1,2} {
\draw (n\x0)--(n\x1)--(n\x2);
\draw[black,densely dashed,bend right=47] (n\x0) to (n\x2);
}

\end{tikzpicture}
\caption{The Cayley graph $\operatorname{Cay}(\mathbb Z_3^2,
\{\pm(1,0),\pm(0,1)\})\cong C_3\square C_3$.
Dashed curved edges represent the wrap-around connections.}
\label{fig:prelim-cayley}
\end{figure}
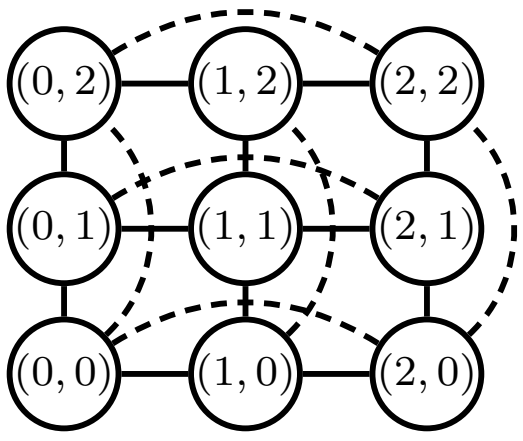

The quotients arising from our constructions
will be described using Cayley graphs. Let
$\Gamma$ be a finite abelian group and let
$S\subseteq\Gamma\setminus\{0\}$ be symmetric,
that is, $S=-S$. The
\emph{Cayley graph} $\operatorname{Cay}(\Gamma,S)$
has vertex set $\Gamma$, with two vertices
$g,h\in\Gamma$ adjacent whenever $h-g\in S$.
When $\Gamma=\mathbb Z_N$, such a graph is
called a \emph{circulant}. In particular,
$C_N(1,s)$ denotes the circulant with step set
$\{\pm1,\pm s\}$. Figure~\ref{fig:prelim-cayley} illustrates a Cartesian product of two cycles as a Cayley graph.

These notions will allow us to pass from
efficient dominating sets in Cartesian products
to smaller quotient graphs whose spanning trees
can be enumerated.

\FloatBarrier

\section{Efficient domination and edge-deletion stability}
\label{sec:codes-robust}

Efficient dominating sets play a central role in the study
of $[k]$-Roman domination of regular graphs. Besides
providing a natural construction of optimal dominating
functions, they allow us to identify spanning subgraphs
that retain the same domination number. We develop this
connection for Cartesian products of cycles and show
that it leads to spanning trees preserving the optimum.

We begin by recalling two results from
\cite{BrezovnikZerovnik2026a}: the regular-graph lower
bound (Proposition~4) and monotonicity under spanning
edge deletion (Lemma~9).

\begin{proposition}[{\cite{BrezovnikZerovnik2026a}}]
\label{prop:regular-bound}
Let $k,r\ge 1$, and let $G$ be an $r$-regular graph.
Then
\[
\gk(G)\ge
\left\lceil\frac{(k+1)|V(G)|}{r+1}\right\rceil.
\]
\end{proposition}

\begin{lemma}[{\cite{BrezovnikZerovnik2026a}}]
\label{lem:monotonicity}
Let $k\ge 1$, and let $H$ be a spanning subgraph
of a graph $G$. Then
\[
\gk(G)\le \gk(H).
\]
\end{lemma}

The lower bound in Proposition~\ref{prop:regular-bound}
is attained whenever a regular graph admits an
efficient dominating set, as proved in
\cite[Proposition~5]{BrezovnikZerovnik2026a}.

\begin{corollary}[\cite{BrezovnikZerovnik2026a}]
\label{obs:efficient-regular}
Let $k\ge1$, and let $G$ be an $r$-regular graph
with an efficient dominating set $D$. Then
\[
\gk(G)=(k+1)|D|
=(k+1)\gamma(G)
=\frac{(k+1)|V(G)|}{r+1}.
\]
\end{corollary}

For Cartesian products of cycles, the regular-graph
lower bound and monotonicity together give a bound
that holds for every spanning subgraph, independently
of the existence of an efficient dominating set.

\begin{corollary}\label{thm:spanning-lower-bound}
Let $d,k\ge1$ and $m_1,\ldots,m_d\ge3$.
If $H$ is a spanning subgraph of
$T=C_{m_1}\square\cdots\square C_{m_d}$, then
\begin{equation}\label{eq:spanning-lower-bound}
\gk(H)\ge\gk(T)\ge
\left\lceil
\frac{(k+1)m_1\cdots m_d}{2d+1}
\right\rceil.
\end{equation}
\end{corollary}

\begin{proof}
Since $T$ is $2d$-regular, the second inequality
follows from Proposition~\ref{prop:regular-bound}.
The first follows from Lemma~\ref{lem:monotonicity}.
\end{proof}

We next identify products of cycles for which this lower
bound is attained. {For completeness, we restate the
group-homomorphism construction for perfect Lee codes of
AlBdaiwi, Hor\'ak, and Milazzo~\cite[Theorem~2]{AlBdaiwiHorakMilazzo2009}
and give its proof in the language of efficient domination in graphs.}
A $1$-perfect Lee code in $\prod_{i=1}^d\mathbb Z_{m_i}$
is equivalent to an efficient dominating set in the Cartesian
product $\square_{i=1}^d C_{m_i}$.
Indeed, the Lee distance on this product of cyclic groups
coincides with the graph distance in the corresponding torus,
so the Lee balls of radius one are precisely the closed
neighborhoods.
The order of a group element $s$ is denoted by
$\operatorname{ord}(s)$.

\begin{proposition}\label{prop:abelian-code}
Let $d\ge1$, $m_1,\ldots,m_d\ge3$, and $q=2d+1$.
Suppose that there exist a finite abelian group
$\Gamma$ of order $q$ and elements
$s_1,\ldots,s_d\in\Gamma$ such that
\[
\Gamma=\{0,\pm s_1,\ldots,\pm s_d\}
\]
and
\[
m_i s_i=0, \qquad i=1,\ldots,d,
\]
that is, $\operatorname{ord}(s_i)\mid m_i$ for every $i$.
Then the fibers of
\[
\varphi:\prod_{i=1}^d\mathbb Z_{m_i}\longrightarrow\Gamma,
\qquad \varphi(x_1,\ldots,x_d)=\sum_{i=1}^d x_is_i,
\]
partition $V(T)$, where $T=\square_{i=1}^d C_{m_i}$,
into $q$ efficient dominating sets, each of size
$|V(T)|/q$.
\end{proposition}

\begin{proof}
We identify the vertex set of $T$ with
\[
V(T)=\mathbb{Z}_{m_1}\times\cdots\times
\mathbb{Z}_{m_d}
\]
and define
\[
\varphi(x_1,\ldots,x_d)
=\sum_{i=1}^d x_i s_i.
\]
Since $m_i s_i=0$ for every $i$, the value of
$\varphi$ does not depend on the choice of
representatives of the coordinates. Hence
$\varphi$ is a well-defined group homomorphism.

We may regard the elements of $\Gamma$ as
$q=2d+1$ different colors, assigning to each
vertex $x$ the color $\varphi(x)$.

Let $x\in V(T)$. Its closed neighborhood
consists of $x$ itself and the $2d$ vertices
obtained by moving one step in either
direction along each coordinate. Since
\[
\varphi(x\pm e_i)=\varphi(x)\pm s_i,
\]
the colors appearing in $N_T[x]$ are
\[
\varphi(x),\quad
\varphi(x)\pm s_1,\quad\ldots,\quad
\varphi(x)\pm s_d.
\]
These are precisely the $q$ elements
of $\Gamma$, each appearing exactly once:
adding the fixed element $\varphi(x)$
simply permutes the elements of $\Gamma$.

Consequently, every closed neighborhood
contains exactly one vertex of each color.

For any $g\in\Gamma$, let
\[
D_g=\{x\in V(T):\varphi(x)=g\}
\]
be the set of vertices colored $g$.
Since every closed neighborhood contains
exactly one vertex of color $g$, we have
\[
|N_T[x]\cap D_g|=1
\qquad\text{for every }x\in V(T).
\]
Therefore each $D_g$ is an efficient
dominating set, and the $q$ color classes
form a partition of $V(T)$.

Finally, every color occurs, so $\varphi$
is surjective. As the fibers of a group
homomorphism are cosets of its kernel,
they all have the same cardinality. Hence
\[
|D_g|=\frac{|V(T)|}{q}
=\frac{m_1\cdots m_d}{2d+1}
=\frac{1}{2d+1}\prod_{i=1}^d m_i
\]
for every $g\in\Gamma$.

\end{proof}

The cyclic construction, also appearing in
\cite[Corollary~15]{Dejter2008}, is obtained by taking
$\Gamma=\mathbb Z_q$ and $s_i=i$.

\begin{proposition}[\cite{Dejter2008}]
\label{prop:modular-code}
Let $d\ge1$, $m_1,\ldots,m_d\ge3$, and $q=2d+1$.
If $q\mid i m_i$ for every $1\le i\le d$, then
\[
D_j=\left\{(x_1,\ldots,x_d):
  \sum_{i=1}^{d}ix_i\equiv j\pmod q\right\},
\qquad j\in\mathbb Z_q,
\]
partition $V(T)$, $T=\square_{i=1}^d C_{m_i}$,
into efficient dominating sets of size $|V(T)|/q$.
\end{proposition}

\begin{proof}
Take $\Gamma=\mathbb Z_q$ and $s_i=i$ in
Proposition~\ref{prop:abelian-code}.
\end{proof}

The cyclic compatibility condition $q\mid im_i$ is equivalent to
\[
\frac{q}{\gcd(q,i)}\mid m_i
\qquad (1\le i\le d).
\]
Indeed, writing $g=\gcd(q,i)$, the condition
$q\mid im_i$ is equivalent to
$q/g\mid (i/g)m_i$, and hence to
$q/g\mid m_i$, since $\gcd(q/g,i/g)=1$.
This condition is sufficient, but not necessary,
for the existence of an efficient dominating set
in a general torus.

Combining Proposition~\ref{prop:abelian-code} with
Corollary~\ref{obs:efficient-regular} yields the following exact
$[k]$-Roman domination number.

\begin{theorem}\label{thm:exact-tori}
Let $d,k\ge1$ and $m_i\ge3$. Suppose there are a finite
abelian group $\Gamma$ of order $2d+1$ and elements $s_i$
satisfying the conditions of Proposition~\ref{prop:abelian-code},
that is, $\Gamma=\{0,\pm s_1,\ldots,\pm s_d\}$ and
$\operatorname{ord}(s_i)\mid m_i$ for every $i$.
Then
\begin{equation}\label{eq:exact-tori}
\gk(C_{m_1}\square\cdots\square C_{m_d})
=\frac{(k+1)m_1\cdots m_d}{2d+1}
=\frac{k+1}{2d+1}\prod_{i=1}^d m_i.
\end{equation}
In particular, the identity holds whenever $(2d+1)\mid i m_i$
for $1\le i\le d$.
\end{theorem}

\begin{proof}
Proposition~\ref{prop:abelian-code} supplies an efficient
dominating set of size {$m_1\cdots m_d/(2d+1)$}.
Apply Corollary~\ref{obs:efficient-regular}.
\end{proof}

\begin{exampleunnumbered}
Dejter~\cite[Section~8]{Dejter2008} showed
that the cyclic compatibility condition does
not require every cycle length to be divisible
by $q=2d+1$. For $d=4$ and $q=9$, consider
\[
T=C_9\square C_9\square C_3\square C_9.
\]
Here $9\mid i m_i$ for every $1\le i\le4$,
although $9\nmid m_3$. Consequently,
\[
D_0=\left\{(x_1,x_2,x_3,x_4):
x_1+2x_2+3x_3+4x_4\equiv0\pmod9\right\}
\]
is an efficient dominating set with
$|D_0|=243$, yielding
\[
\gk(T)=243(k+1).
\]
\end{exampleunnumbered}

The same cyclic construction also applies in
higher dimensions. For instance, let $d=7$,
$q=15$, and consider
\[
T=C_{15}\square C_{15}\square C_5
\square C_{15}\square C_3
\square C_{15}\square C_{15}.
\]
Since $15\mid i m_i$ for every $i$,
each modular class contains $15^5$ vertices,
and hence
\[
\gk(T)=15^5(k+1).
\]

The group-theoretic construction in
Proposition~\ref{prop:abelian-code} goes
further: it also applies to tori that do
not satisfy the cyclic compatibility
condition $q\mid i m_i$.
To illustrate this, consider
\[
T=C_3^{\square4}.
\]
Here $d=4$ and $q=9$, but the cyclic
compatibility condition fails, since
$9\nmid m_1$. Nevertheless, taking
\[
\Gamma=\mathbb Z_3^2,\qquad
(s_1,s_2,s_3,s_4)=
((1,0),(0,1),(1,1),(1,-1)),
\]
we obtain
\[
\Gamma=\{0,\pm s_1,\pm s_2,\pm s_3,\pm s_4\},
\qquad 3s_i=0
\]
for every $i=1,2,3,4$.
Thus Proposition~\ref{prop:abelian-code}
provides a partition into nine efficient
dominating sets, each of size $9$, and
\[
\gk(C_3^{\square4})=9(k+1).
\]
This example shows that allowing noncyclic
abelian groups extends the range of tori
covered by the cyclic construction.

The construction in Proposition~\ref{prop:abelian-code}
has a natural algebraic interpretation.
The map
\[
\varphi:\mathbb Z_{m_1}\times\cdots\times
\mathbb Z_{m_d}\longrightarrow\Gamma
\]
is a group homomorphism, and the efficient
dominating set $D_0=\varphi^{-1}(0)$ is
precisely its kernel. More generally, each
set $D_g=\varphi^{-1}(g)$ is a coset of
$\ker\varphi$.

In the particular case $C_3^{\square4}$,
the map $\varphi:\mathbb Z_3^4\to\mathbb Z_3^2$
is linear over $\mathbb Z_3$, so its kernel
is a linear perfect code.

However, an efficient dominating set need
not be assumed to arise as the kernel of
a group homomorphism or one of its cosets.
The following theorem characterizes the
existence of efficient dominating sets
in four-dimensional tori without imposing
any such algebraic restriction.

We first establish
a short auxiliary lemma based on a standard fact
from rational linear algebra.

\begin{lemma}\label{lem:trace-3power}
Let $R$ be a linear operator on a finite-dimensional
vector space $V$ over $\mathbb Q$, satisfying
$R^{3^a}=I$ for some $a\ge1$. Then
\[
\operatorname{tr}(I+R+R^{-1})\ge0.
\]
Moreover, equality holds if and only if
$I+R+R^{-1}=0$.
\end{lemma}

\begin{proof}
We use the standard factorization
\[
X^{3^a}-1
=(X-1)\prod_{j=1}^a
\left(1+X^{3^{j-1}}+X^{2\cdot3^{j-1}}\right)
\]
into irreducible polynomials over $\mathbb Q$.

Since these factors are distinct, $V$ decomposes
into the corresponding $R$-invariant subspaces
$V_0,V_1,\ldots,V_a$.

On $V_0$, we have $R=I$, so
$I+R+R^{-1}=3I$. Its trace is therefore
$3\dim V_0$.

On $V_1$, the relation $R^2+R+I=0$
holds. Multiplying by $R^{-1}$ gives
$I+R+R^{-1}=0$, so its trace is zero.

Finally, for $j\ge2$, the characteristic
polynomial of $R$ on $V_j$ is a power of
the cyclotomic polynomial $\Phi_{3^j}(X)$.
Since the coefficient of the second-highest
degree in this polynomial is zero, we have
$\operatorname{tr}(R)=0$ on $V_j$.
The same holds for $R^{-1}$, since
$\Phi_{3^j}(X)$ is reciprocal.
Consequently,
\[
\operatorname{tr}(I+R+R^{-1})=\dim V_j
\]
on this subspace.

Adding these contributions gives
\[
\operatorname{tr}(I+R+R^{-1})
=3\dim V_0+\sum_{j=2}^a\dim V_j
\ge0.
\]
Equality is possible only when $V_0$ and
all $V_j$ with $j\ge2$ are zero. Hence
$V=V_1$, where $I+R+R^{-1}=0$.
The converse is immediate.
\end{proof}

\begin{theorem}\label{thm:four-dimensional-characterization}
Let
\[
T=C_{m_1}\square C_{m_2}\square
C_{m_3}\square C_{m_4},
\qquad m_i\ge3.
\]
Then $T$ admits an efficient dominating set
if and only if $3\mid m_i$ for every
$i=1,2,3,4$.
\end{theorem}

\begin{proof}
If all $m_i$ are divisible by $3$, the
construction in Proposition~\ref{prop:abelian-code}
applies with $\Gamma=\mathbb Z_3^2$ and
\[
s_1=(1,0),\quad s_2=(0,1),\quad
s_3=(1,1),\quad s_4=(1,-1).
\]
This gives an efficient dominating set.

Conversely, suppose that $D$ is an efficient
dominating set of $T$. By the necessary condition
of Masters, Stout, and Van Wieren
\cite[Lemma~5.11]{MastersStoutVanWieren1996},
\[
9\mid m_i m_j\qquad(i\ne j).
\]
Suppose, to the contrary, that $3\nmid m_1$.
The above conditions then imply
\[
9\mid m_2,\qquad
9\mid m_3,\qquad
\text{and}\qquad 9\mid m_4.
\]

Write $m_i=3^{a_i}u_i$ for $i=2,3,4$,
where $a_i\ge2$ and $3\nmid u_i$, and put
\[
H=\mathbb Z_{3^{a_2}}\times
\mathbb Z_{3^{a_3}}\times
\mathbb Z_{3^{a_4}}.
\]

Project each vertex $(x_1,x_2,x_3,x_4)$
onto
\[
(x_2\bmod 3^{a_2},
 x_3\bmod 3^{a_3},
 x_4\bmod 3^{a_4})\in H.
\]
Each fiber of this projection contains
$M=m_1u_2u_3u_4$ vertices, where $3\nmid M$.
For $y\in H$, let $F(y)$ denote the
number of vertices of $D$ in the fiber
above $y$.

Since every vertex is dominated exactly once,
summing the closed-neighborhood equations
over each fiber of the projection gives
\begin{equation}\label{eq:projected-four}
3F(y)+\sum_{i=2}^4
\bigl(F(y+e_i)+F(y-e_i)\bigr)=M.
\end{equation}
Here the coefficient $3$ accounts for the
vertex itself and its two neighbors in the
first coordinate, whose projections coincide.

The constant function $M/9$ satisfies
\eqref{eq:projected-four}. Hence
$h=F-M/9$ satisfies the corresponding
homogeneous equation
\[
\sum_{i=2}^4\bigl(h(y)+h(y+e_i)+h(y-e_i)\bigr)=0
\qquad\text{for every }y\in H.
\]

Let $W$ be the set of all functions
$f:H\to\mathbb Q$ of the form
\[
f(y)=\sum_{a\in H}c_a h(y+a),
\qquad c_a\in\mathbb Q.
\]
Since $H$ is finite, $W$ is a finite-dimensional vector
space over $\mathbb Q$, and $h\in W$ (take $c_0=1$ and all
other coefficients zero).

For $i=2,3,4$, define the coordinate
shift $R_i:W\to W$ by
\[
(R_i f)(y)=f(y+e_i).
\]
Each $R_i$ is linear and maps $W$ into itself, because
translating a function $h(y+a)$ by $e_i$ gives another
translate $h(y+a+e_i)$ of $h$. The inverse shift is given by
$(R_i^{-1}f)(y)=f(y-e_i)$, so $R_i$ is an automorphism of $W$.

The homogeneous equation is linear and invariant under
translations: replacing $y$ by $y+a$ shows that it is
satisfied by every translate of $h$, and hence by every
linear combination of such translates. Thus for every
$f\in W$ and every $y\in H$,
\[
\begin{aligned}
\sum_{i=2}^4\bigl((I+R_i+R_i^{-1})f\bigr)(y)
&=\sum_{i=2}^4\bigl(f(y)+f(y+e_i)+f(y-e_i)\bigr)\\
&=0.
\end{aligned}
\]
In other words, the sum of the three linear operators is the
zero operator on $W$:
\[
\sum_{i=2}^4(I+R_i+R_i^{-1})=0
\quad\text{on }W.
\]
Since the $i$-th coordinate of $H$
belongs to $\mathbb Z_{3^{a_i}}$, we have
\[
R_i^{3^{a_i}}=I
\qquad(i=2,3,4).
\]

We can now apply Lemma~\ref{lem:trace-3power} to each
$R_i$ on the same rational vector space $W$.
By linearity of the trace, taking traces of the operator
identity above gives
\[
\sum_{i=2}^4
\operatorname{tr}(I+R_i+R_i^{-1})=0.
\]
By Lemma~\ref{lem:trace-3power}, each term
is nonnegative. Thus all three traces
must be zero, and the same lemma gives
\[
I+R_i+R_i^{-1}=0
\qquad(i=2,3,4).
\]

Since $h\in W$, the identity for $i=2$ implies
\[
h(y)+h(y+e_2)+h(y-e_2)=0.
\]
Substituting $h=F-M/9$ and moving the three constant terms
to the right-hand side, we obtain
\[
F(y)+F(y+e_2)+F(y-e_2)=\frac{M}{3}.
\]
The left-hand side is an integer, whereas
$3\nmid M$, a contradiction.

Therefore every $m_i$ is divisible by $3$,
which completes the proof.
\end{proof}

For context, the prime-parameter characterization
of Masters, Stout, and Van Wieren
\cite[Proposition~5.12]{MastersStoutVanWieren1996}
does not directly apply here, since
$2d+1=9$ for $d=4$.
For the equal-length case $C_m^{\square4}$,
Abiad, Neri, and Reijnders
\cite[Theorem~37]{AbiadNeriReijnders2025}
characterized the existence of perfect Lee codes
without a linearity assumption.
The theorem above treats arbitrary, possibly
different, cycle lengths and does not assume
that the efficient dominating set arises from
a group homomorphism.

\begin{exampleunnumbered}
Consider the four-dimensional torus
\[
T=C_4\square C_9\square C_9\square C_9.
\]
Its order is $4\cdot9^3$, which is divisible
by $9$. Moreover, the necessary condition
of Masters, Stout, and Van Wieren
\cite[Lemma~5.11]{MastersStoutVanWieren1996}
is satisfied, since
\[
9\mid m_i m_j
\qquad\text{for all }i\ne j.
\]
Thus, these necessary conditions do not rule
out the existence of an efficient dominating
set. However, Theorem~
\ref{thm:four-dimensional-characterization}
shows that no such set exists, because
$3\nmid m_1=4$.
This illustrates the additional obstruction
provided by our characterization for tori
with unequal cycle lengths.
\end{exampleunnumbered}

An efficient dominating set also specifies a set of edges
whose retention suffices to preserve the optimal value.

\begin{proposition}\label{prop:preserved-exact-values}
Let $k,r\ge 1$, let $G$ be an $r$-regular graph, and let $D$ be
an efficient dominating set of $G$. If $H$ is a spanning subgraph
of $G$ satisfying
\begin{equation}\label{eq:preserved-edges}
\{uv\in E(G):\{u,v\}\cap D\ne\varnothing\}\subseteq E(H),
\end{equation}
then
\begin{equation}\label{eq:preserved-exact-values}
\gk(H)=\frac{(k+1)|V(G)|}{r+1}.
\end{equation}
\end{proposition}

\begin{proof}
By Corollary~\ref{obs:efficient-regular} and
Lemma~\ref{lem:monotonicity},
\[
\gk(H)\ge\gk(G)=\frac{(k+1)|V(G)|}{r+1}.
\]
Every vertex outside $D$ has a unique neighbor in $D$.
Condition~\eqref{eq:preserved-edges} ensures that this edge is
present in $H$. Consequently, assigning $k+1$ to every vertex of
$D$ and zero elsewhere is still a $[k]$-RDF on $H$, of weight
$(k+1)|D|=(k+1)|V(G)|/(r+1)$. This proves equality.
\end{proof}

The edges incident with $D$ form a spanning forest $S_D$ of
$|D|$ vertex-disjoint stars $K_{1,r}$. Thus every spanning
subgraph containing $S_D$ has the same $[k]$-Roman domination
number as $G$. For $T=C_{5a}\square C_{5b}$, the forest $S_D$
contains $20ab$ of the $50ab$ edges of $T$. The remaining
$30ab$ edges can be retained or deleted independently, giving
$2^{30ab}$ distinct spanning subgraphs containing this fixed
forest (with the vertices of $T$ regarded as labeled).

We now ask how sparse such a subgraph can be while remaining
connected. Since $S_D$ is a forest and $G$ is connected, the stars
can be joined by the minimum possible number of additional edges.

\begin{theorem}\label{thm:connected-exact}
Let $k,r\ge 1$, and let $G$ be a connected
$r$-regular graph of order $n$ with an efficient
dominating set $D$. Then, for every integer $m$
with
\[
n-1\le m\le \frac{rn}{2},
\]
there exists a connected spanning subgraph $H$
of $G$ with exactly $m$ edges such that
\[
\gk(H)=\frac{(k+1)n}{r+1}.
\]
\end{theorem}

\begin{proof}
Since $D$ is an efficient dominating set, the
edges incident with $D$ form a spanning forest
$S_D$ consisting of $t=n/(r+1)$ disjoint
stars $K_{1,r}$.

Contracting these stars produces a connected
multigraph with $t$ vertices. Choose a spanning
tree of this multigraph and lift its $t-1$
edges to the corresponding edges of $G$.
Together with $S_D$, these edges form a
spanning tree $F$ of $G$ containing every
edge incident with $D$.

By Proposition~\ref{prop:preserved-exact-values},
\[
\gk(F)=\frac{(k+1)n}{r+1}.
\]

Since $|E(F)|=n-1$ and $|E(G)|=rn/2$,
we may add any $m-(n-1)$ edges from
$E(G)\setminus E(F)$. The resulting connected
spanning subgraph $H$ has exactly $m$ edges
and still contains $S_D$. Hence
Proposition~\ref{prop:preserved-exact-values}
gives
\[
\gk(H)=\frac{(k+1)n}{r+1},
\]
as required.
\end{proof}

In particular, taking $m=n-1$ yields a spanning
tree that preserves the original $[k]$-Roman
domination number. We illustrate this construction
on a small toroidal grid.

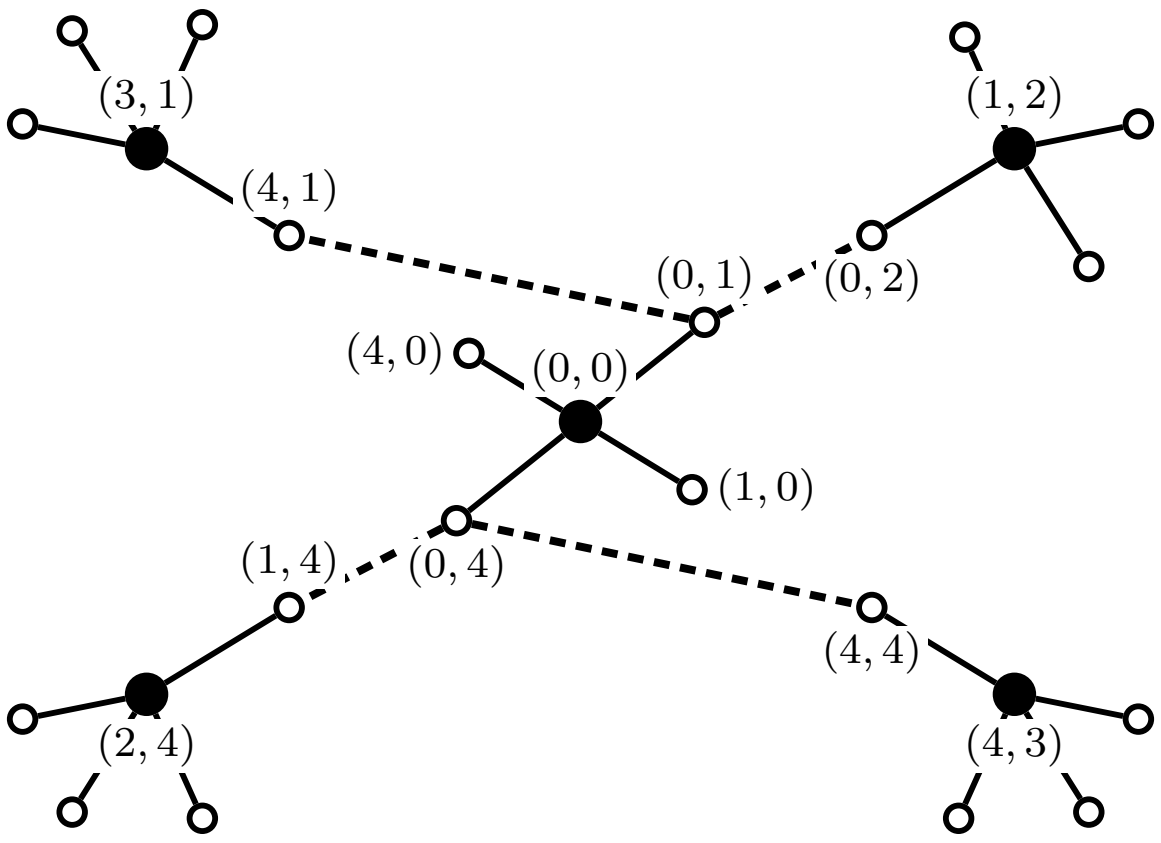
\begin{figure}[H]
\centering
\begin{tikzpicture}[line width=1.1pt,scale=.82,
  leaf/.style={circle,draw,line width=1.1pt,fill=white,inner sep=1.7pt},
  center/.style={circle,draw,line width=1.1pt,fill=black,inner sep=2.5pt},
  every label/.style={font=\scriptsize,fill=white,inner sep=1pt},
  bridge/.style={densely dashed,line width=1.5pt}]
\node[center,label=above:{$(0,0)$}] (a) at (0,0) {};
\node[leaf,label=above:{$(0,1)$}] (a1) at (1,.8) {};
\node[leaf,label=below:{$(0,4)$}] (a4) at (-1,-.8) {};
\node[leaf,label=right:{$(1,0)$}] (a2) at (.9,-.55) {};
\node[leaf,label=left:{$(4,0)$}] (a3) at (-.9,.55) {};
\node[center,label=above:{$(1,2)$}] (b) at (3.5,2.2) {};
\node[leaf,label=below:{$(0,2)$}] (b1) at (2.35,1.5) {};
\node[leaf] (b2) at (3.1,3.1) {};
\node[leaf] (b3) at (4.5,2.4) {};
\node[leaf] (b4) at (4.1,1.25) {};
\node[center,label=below:{$(2,4)$}] (c) at (-3.5,-2.2) {};
\node[leaf,label=above:{$(1,4)$}] (c1) at (-2.35,-1.5) {};
\node[leaf] (c2) at (-4.5,-2.4) {};
\node[leaf] (c3) at (-4.1,-3.15) {};
\node[leaf] (c4) at (-3.05,-3.2) {};
\node[center,label=above:{$(3,1)$}] (d) at (-3.5,2.2) {};
\node[leaf,label=above:{$(4,1)$}] (d1) at (-2.35,1.5) {};
\node[leaf] (d2) at (-4.5,2.4) {};
\node[leaf] (d3) at (-4.1,3.15) {};
\node[leaf] (d4) at (-3.05,3.2) {};
\node[center,label=below:{$(4,3)$}] (e) at (3.5,-2.2) {};
\node[leaf,label=below:{$(4,4)$}] (e1) at (2.35,-1.5) {};
\node[leaf] (e2) at (4.5,-2.4) {};
\node[leaf] (e3) at (4.1,-3.15) {};
\node[leaf] (e4) at (3.05,-3.2) {};
\begin{scope}[on background layer]
\foreach \c/\v in {a/a1,a/a2,a/a3,a/a4,b/b1,b/b2,b/b3,b/b4,
c/c1,c/c2,c/c3,c/c4,d/d1,d/d2,d/d3,d/d4,e/e1,e/e2,e/e3,e/e4}
  \draw[line width=1.1pt] (\c)--(\v);
\draw[bridge] (a1)--(b1);
\draw[bridge] (a4)--(c1);
\draw[bridge] (a1)--(d1);
\draw[bridge] (a4)--(e1);
\end{scope}
\end{tikzpicture}

\caption{An optimum-preserving spanning tree of
$C_5\square C_5$. Filled vertices are assigned $k+1$,
unfilled vertices zero, and dashed edges connect
the five disjoint stars.}
\label{fig:exact-tree}
\end{figure}

\begin{example}\label{ex:explicit-tree}
Consider $T=C_5\square C_5$. The efficient dominating set
\[
D_0=\{(0,0),(1,2),(2,4),(3,1),(4,3)\}
\]
{determines five vertex-disjoint stars $K_{1,4}$.} Add the four edges
\[
\begin{aligned}
&\{(0,1),(0,2)\},\qquad \{(0,4),(1,4)\},\\
&\{(0,1),(4,1)\},\qquad \{(0,4),(4,4)\}.
\end{aligned}
\]
The four edges join the five stars in a tree, so their union
with $S_{D_0}$ is a spanning tree $F$, illustrated in
Figure~\ref{fig:exact-tree}. By
Proposition~\ref{prop:preserved-exact-values},
$\gk(F)=5(k+1)$ for every $k\ge1$.
\end{example}

\subsection{Arbitrary edge deletions}
\label{subsec:deletion}

The preceding results show that the $[k]$-Roman domination
number is preserved when all edges of a prescribed star forest
are retained. We now consider a different question: what can
be said when edges are deleted arbitrarily, with no requirement
to preserve any particular star forest? Our approach is to
repair the labeling supported on an efficient dominating set
and then choose a set requiring as few repairs as possible.

The following elementary lemma provides the necessary
repair rule.

\begin{lemma}\label{lem:repair}
Let $G$ be a graph, let $k\ge1$, and let
$D$ be any subset of $V(G)$. Put
$U=V(G)\setminus N_G[D]$. Then
\[
\gk(G)\le (k+1)|D|+k|U|.
\]
\end{lemma}

\begin{proof}
Define $f:V(G)\to\{0,1,\ldots,k+1\}$ by
\[
f(v)=
\begin{cases}
k+1, & v\in D,\\
k,   & v\in U,\\
0,   & \text{otherwise}.
\end{cases}
\]
We show that $f$ is a $[k]$-Roman dominating
function. Only vertices assigned zero need to
be checked. Every such vertex $v$ has at least
one neighbor in $D$. Let
$a=|N_G(v)\cap D|\ge1$ and
$b=|N_G(v)\cap U|\ge0$. Then
\[
\begin{aligned}
\sum_{u\in N_G[v]}f(u)-(k+|\AN(v)|)
&=(k+1)a+kb-k-a-b\\
&=k(a-1)+(k-1)b\ge0.
\end{aligned}
\]
Thus $f$ is a $[k]$-Roman dominating function
of weight $(k+1)|D|+k|U|$, proving the bound.
\end{proof}

The lemma applies to any vertex set $D$, but it is
particularly useful when several efficient dominating sets
are available. In that case, we can distribute the effect
of deleted edges among the corresponding dominating sets
and select one with few uncovered vertices.

\begin{theorem}\label{thm:arbitrary-deletions}
Let $k\ge1$, and let $G$ be an $r$-regular graph of order
$N$ whose vertex set can be partitioned into $r+1$
efficient dominating sets $D_0,\ldots,D_r$.
If $S\subseteq E(G)$ and $|S|=s$, then
\begin{equation}\label{eq:deletion-stability}
\frac{(k+1)N}{r+1}\le\gk(G-S)
\le\frac{(k+1)N}{r+1}
+k\left\lfloor\frac{2s}{r+1}\right\rfloor.
\end{equation}
In particular, deleting any $s\le\lfloor r/2\rfloor$
edges preserves the $[k]$-Roman domination number.
\end{theorem}

\begin{proof}
Since each $D_j$ is an efficient dominating set
of the $r$-regular graph $G$, we have
$|D_j|=N/(r+1)$. By
Corollary~\ref{obs:efficient-regular},
\[
\gk(G)=\frac{(k+1)N}{r+1}.
\]
Let $H=G-S$ and put
$U_j=V(G)\setminus N_H[D_j]$.

For each vertex $v\notin D_j$, let $w_j(v)$ be its
unique neighbor in $D_j$. As vertices of $D_j$ remain
covered by themselves,
\[
v\in U_j\quad\Longleftrightarrow\quad
v\notin D_j\ \text{ and }\ vw_j(v)\in S.
\]
Consequently, the pairs $(v,j)$ with $v\in U_j$
are in bijection with the oriented deleted edges
$vw$, where $j$ is the unique index for which
$w\in D_j$. Each deleted edge has two orientations,
and therefore
\[
\sum_{j=0}^{r}|U_j|=2s.
\]
It follows that some $j$ satisfies
\[
|U_j|\le
\left\lfloor\frac{2s}{r+1}\right\rfloor.
\]

Applying Lemma~\ref{lem:repair} to $D_j$ in $H$
yields the upper bound. The lower bound follows
from Lemma~\ref{lem:monotonicity}.
If $s\le\lfloor r/2\rfloor$, then $2s<r+1$,
so the upper and lower bounds coincide.
\end{proof}

The partition condition in
Theorem~\ref{thm:arbitrary-deletions}
can also be expressed in terms of the domatic number,
which we recall below.

\begin{definitionunnumbered}
The \emph{domatic number} $d_{\mathrm{dom}}(G)$
of a graph $G$ is the maximum number of sets in
a partition of $V(G)$ into dominating sets.
\end{definitionunnumbered}

For an $r$-regular graph,
$d_{\mathrm{dom}}(G)\le r+1$.
Equality holds precisely when $V(G)$ can be
partitioned into $r+1$ efficient dominating sets:
each closed neighborhood has $r+1$ vertices
and must meet every dominating class, hence
exactly once. Thus the hypothesis of
Theorem~\ref{thm:arbitrary-deletions} is
equivalent to $d_{\mathrm{dom}}(G)=r+1$.

\begin{figure}[H]
\centering
\begin{tikzpicture}[line width=1.1pt,scale=1.0,every node/.style={font=\small}]
  \foreach \i in {0,...,9}{
    \pgfmathsetmacro{\ang}{90-36*\i}
    \coordinate (p\i) at (\ang:2.35cm);
  }
  \foreach \i in {0,...,9}{
    \pgfmathtruncatemacro{\j}{mod(\i+1,10)}
    \ifnum\i=0\else
      \draw[black,line width=1.1pt] (p\i)--(p\j);
    \fi
  }
  \foreach \i in {0,...,9}{
    \pgfmathtruncatemacro{\j}{mod(\i+2,10)}
    \ifnum\i=2\else
      \draw[black,line width=1.1pt] (p\i)--(p\j);
    \fi
  }
  \draw[black,densely dashed,line width=1.7pt] (p0)--(p1);
  \draw[black,densely dashed,line width=1.7pt] (p2)--(p4);
  \foreach \v in {0,...,9}{
    \ifnum\v=3
      \node[circle,draw=black,double,double distance=0.75pt,
        line width=1.1pt,fill=white,inner sep=0pt,
        minimum size=8.2mm,font=\bfseries] at (p\v) {$\v$};
    \else\ifnum\v=8
      \node[circle,draw=black,double,double distance=0.75pt,
        line width=1.1pt,fill=white,inner sep=0pt,
        minimum size=8.2mm,font=\bfseries] at (p\v) {$\v$};
    \else
      \node[circle,draw=black,line width=1.1pt,
        fill=white,inner sep=0pt,minimum size=8.2mm]
        at (p\v) {$\v$};
    \fi\fi
  }
  
\end{tikzpicture}

\caption{The circulant $C_{10}(1,2)$, with vertices
labeled modulo $10$ and edges joining vertices at
cyclic distance one or two. The five opposite pairs
$\{j,j+5\}$, $j=0,\ldots,4$, form a partition into
efficient dominating sets. The dashed edges
$\{0,1\}$ and $\{2,4\}$ are deleted, while the
double-circled pair $\{3,8\}$ remains an efficient
dominating set of the resulting graph.}
  \label{fig:deletion-partition}
\end{figure}
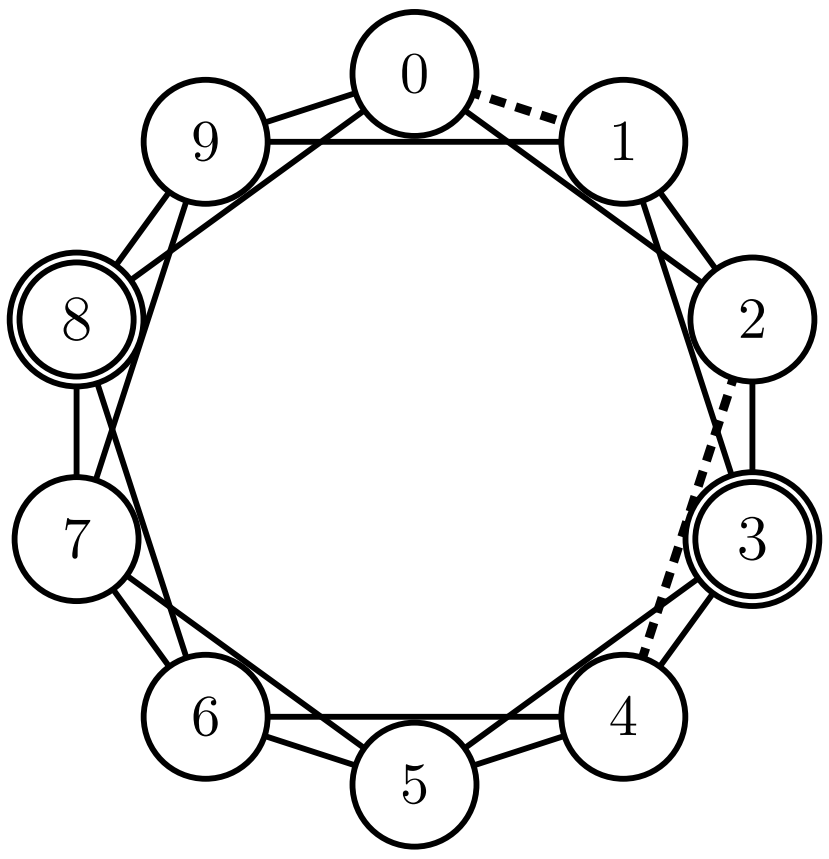

As an illustration, consider the circulant
$C_{10}(1,2)$. The five pairs
$D_j=\{j,j+5\}$, $j=0,\ldots,4$,
partition its vertex set into efficient
dominating sets. Figure~\ref{fig:deletion-partition}
shows the deletion of edge $\{0,1\}$ and edge $\{2,4\}$.
The class $D_3=\{3,8\}$ remains efficiently
dominating. More generally,
Theorem~\ref{thm:arbitrary-deletions} yields
\[
\gk(C_{10}(1,2)-S)=2(k+1)
\qquad\text{whenever }|S|\le2.
\]
This circulant will also arise as a star
quotient in Section~\ref{sec:quotients}.

\FloatBarrier

\subsection{Applications of the stability theorem}
\label{subsec:stability-applications}

We now apply Theorem~\ref{thm:arbitrary-deletions}
to abelian Cayley graphs and then consider its
consequences for toroidal grids and Hamming graphs.
We begin by showing that, in an abelian Cayley graph,
the existence of a single efficient dominating set
suffices to obtain the stability bounds.
For further background on perfect codes in abelian
Cayley graphs, see \cite{CameronYapZhou2026}; for a recent
classification concerning Haj\'os groups, see
\cite{HafidhXiaZhou2026}.

\begin{theorem}\label{thm:cayley-perfect-code-stability}
Let $G=\operatorname{Cay}(\Gamma,\Sigma)$ be a finite
abelian Cayley graph of degree $r=|\Sigma|\ge1$
with an efficient dominating set $C$.
Then, for every $k\ge1$ and every
$S\subseteq E(G)$ with $|S|=s$, we have
\[
\frac{(k+1)|\Gamma|}{r+1}
\le \gk(G-S)
\le \frac{(k+1)|\Gamma|}{r+1}
+k\left\lfloor\frac{2s}{r+1}\right\rfloor.
\]
In particular, $\gk(G-S)=\gk(G)$ whenever
$s\le\lfloor r/2\rfloor$.
\end{theorem}

\begin{proof}
Let $B=\{0\}\cup\Sigma$. Since $C$ is an
efficient dominating set, every element of
$\Gamma$ has a unique representation
$c+b$, where $c\in C$ and $b\in B$.
Consequently, the $r+1$ translates
\[
C+b,\qquad b\in B,
\]
are pairwise disjoint and partition $\Gamma$.
Moreover, each translate is an efficient
dominating set, since translations are
automorphisms of $G$.

Thus $G$ admits a partition into $r+1$
efficient dominating sets, and the result
follows directly from
Theorem~\ref{thm:arbitrary-deletions}.
\end{proof}

{The preceding result} also applies to tori that
do not satisfy the earlier sufficient condition
of Klav\v{z}ar and Seifter~\cite{KlavzarSeifter1995},
which requires all cycle lengths to be divisible
by $2d+1$.

For example, $C_9\square C_9\square C_3\square C_9$
satisfies the cyclic compatibility condition of
Dejter~\cite{Dejter2008}, while $C_3^{\square4}$
is covered by the more general abelian group
construction. In both cases, deleting any four
edges preserves the $[k]$-Roman domination number.

We now return to Cartesian products of cycles, where the stability
theorem yields a particularly useful consequence: in a compatible
$d$-dimensional torus, any $d$ edges can be deleted without
changing the $[k]$-Roman domination number, regardless of their
positions. More generally, we obtain the following bound for
an arbitrary number of edge deletions.

\begin{theorem}
\label{thm:torus-deletions}
Let $d,k\ge1$, put $q=2d+1$, and let
$T=C_{m_1}\square\cdots\square C_{m_d}$ with $m_i\ge3$.
Suppose that $T$ admits the group construction of
Proposition~\ref{prop:abelian-code}. If $N=|V(T)|$ and
$S\subseteq E(T)$ has $|S|=s$, then
\[
\frac{(k+1)N}{q}\le\gk(T-S)
\le\frac{(k+1)N}{q}
+k\left\lfloor\frac{2s}{q}\right\rfloor.
\]
In particular, $\gk(T-S)=\gk(T)$ for $|S|\le d$.
The hypothesis holds, in particular, if $q\mid im_i$
for every $i$.
\end{theorem}

\begin{proof}
Proposition~\ref{prop:abelian-code} partitions $V(T)$
into $q$ efficient dominating sets. Since $T$ is
$2d$-regular, apply Theorem~\ref{thm:arbitrary-deletions}.
If $s\le d$, then $2s<q$ and the correction vanishes.
\end{proof}

{In fact, the same bound holds whenever $T$ admits an
efficient dominating set, whether or not it arises from
Proposition~\ref{prop:abelian-code}. This follows directly
from Theorem~\ref{thm:cayley-perfect-code-stability}, since
$T$ is an abelian Cayley graph of degree $2d$.}

The result can also be interpreted in terms of
bondage-type parameters. Recall that the classical
bondage number is the minimum number of edges
whose deletion increases the ordinary domination
number \cite{Fink1990}. Analogously, we define
the $[k]$-Roman bondage number by
\[
b_{[k]R}(G)=\min\bigl\{|S|:
S\subseteq E(G),\
\gk(G-S)>\gk(G)\bigr\},
\]
with value $+\infty$ if no such set exists.

\begin{corollary}\label{cor:BondageTorus}
Let $T=C_{m_1}\square\cdots\square C_{m_d}$ satisfy
the group-construction hypothesis of
Proposition~\ref{prop:abelian-code}. Then, for every
$k\ge1$, $b_{[k]R}(T)\ge d+1$,
where $b_{[k]R}(T)$ is the $[k]$-Roman bondage number of $T$.
\end{corollary}

Hamming graphs provide another application of the
stability theorem. The classical construction of
perfect Hamming codes \cite{MacWilliamsSloane1977}
allows us to establish edge-deletion stability
for this family of graphs. We recall the necessary coding-theoretic
terminology before stating the result.

\begin{definitionunnumbered}
For integers $q\ge2$ and $n\ge1$, the
\emph{$q$-ary Hamming graph} is the Cartesian
product $H_q(n)=K_q^{\square n}$.
Its vertices are the $q^n$ words of length $n$
over an alphabet of size $q$, with two vertices
adjacent if they differ in exactly one coordinate.
The graph is $n(q-1)$-regular.

Now suppose that $q$ is a prime power, $t\ge2$,
and $n=(q^t-1)/(q-1)$. Let $\mathbb F_q$ denote
the finite field with $q$ elements. We identify
the vertices of $H_q(n)$ with the vectors in
$\mathbb F_q^n$ and consider a $t\times n$ matrix
$M$ over $\mathbb F_q$ whose columns contain
one nonzero representative from each
one-dimensional subspace of $\mathbb F_q^t$. Such a matrix is a
\emph{parity-check matrix} of a linear Hamming code.

For $x\in\mathbb F_q^n$, its \emph{syndrome vector}
(relative to $M$) is
\[
\sigma_M(x)=Mx\in\mathbb F_q^t.
\]
For $z\in\mathbb F_q^t$, the corresponding
\emph{syndrome class} is
\[
D_z=\{x\in\mathbb F_q^n:\sigma_M(x)=z\}.
\]
The class $D_0=\ker M$ is the linear Hamming code,
and the other classes are its cosets.
\end{definitionunnumbered}

The choice $n=(q^t-1)/(q-1)$ ensures that
$n(q-1)+1=q^t$, so each closed neighborhood
has exactly as many vertices as there are
possible syndrome vectors.

The syndrome classes introduced above allow us to
apply the general stability theorem to Hamming graphs.
Indeed, we obtain the following result.

\begin{corollary}\label{cor:hamming-deletions}
Let $q$ be a prime power, $t\ge2$, and
$n=(q^t-1)/(q-1)$. For every $k\ge1$ and every
$S\subseteq E(H_q(n))$ with $|S|=s$, we have
\[
(k+1)q^{n-t}\le\gk(H_q(n)-S)
\le(k+1)q^{n-t}
+k\left\lfloor\frac{2s}{q^t}\right\rfloor.
\]
In particular,
\[
\gk(H_q(n)-S)=(k+1)q^{n-t}
\quad\text{whenever }
s\le\left\lfloor\frac{q^t-1}{2}\right\rfloor.
\]
\end{corollary}

\begin{proof}
Let $M$ and $D_z$, $z\in\mathbb F_q^t$, be as
defined above. Since $M$ has rank $t$, its
$q^t$ syndrome classes each contain $q^{n-t}$
vertices.

For any vertex $x\in\mathbb F_q^n$, changing
its $i$th coordinate by a nonzero element
$a\in\mathbb F_q$ changes its syndrome by
$aM_i$, where $M_i$ denotes the $i$th column
of $M$. By the choice of $M$, the vectors
$aM_i$, as $i$ and $a\ne0$ vary, exhaust
$\mathbb F_q^t\setminus\{0\}$ exactly once.

Consequently, every closed neighborhood
contains exactly one vertex from each syndrome
class. Hence the classes $D_z$ partition
$V(H_q(n))$ into $q^t$ efficient dominating
sets. Since $H_q(n)$ is $(q^t-1)$-regular,
the result follows from
Theorem~\ref{thm:arbitrary-deletions}.
\end{proof}

For the binary Hamming graph $H_2(7)$, which is
the $7$-dimensional hypercube, the eight syndrome
classes each contain $16$ vertices.
Consequently, Corollary~\ref{cor:hamming-deletions}
shows that
\[
\gk(H_2(7)-S)=16(k+1)
\qquad\text{whenever }|S|\le3.
\]
Similarly, for the ternary Hamming graph $H_3(4)$,
deleting any four edges preserves the exact value
$9(k+1)$.

More generally, in the binary case $q=2$ and
$n=2^t-1$, we obtain
\[
\gk\bigl(H_2(2^t-1)\bigr)
=(k+1)2^{\,2^t-1-t},
\qquad t\ge2.
\]

\begin{corollary}\label{cor:BondageHamming}
Let $q$ be a prime power, $t\ge2$, and
$n=(q^t-1)/(q-1)$. For every $k\ge1$,
\[
b_{[k]R}(H_q(n))\ge
\left\lfloor\frac{q^t-1}{2}\right\rfloor+1,
\]
where $b_{[k]R}(H_q(n))$ is the $[k]$-Roman bondage number
of the Hamming graph $H_q(n)$.
\end{corollary}

\subsection{Local repair beyond compatible tori}
\label{subsec:boundary-repair}

The preceding results rely on partitions into efficient
dominating sets. We now turn to Cartesian products of
paths and cycles for which such partitions are not
necessarily available. By extending the local repair
approach of Lemma~\ref{lem:repair}, we obtain upper
bounds that also apply when the modular construction
is incompatible with the boundary conditions.

\begin{theorem}\label{thm:boundary-repair}
Let $d,k\ge1$ and $m_1,\ldots,m_d\ge3$ be integers,
and put $q=2d+1$. Consider the Cartesian product
\[
G=G_1\square\cdots\square G_d,
\]
where $G_i\in\{P_{m_i},C_{m_i}\}$, and let
$N=\prod_{i=1}^d m_i$.

Define the set of exceptional coordinates by
\[
J=\bigl\{i\in\{1,\ldots,d\}:
G_i=P_{m_i}\text{ or }
(G_i=C_{m_i}\text{ and }q\nmid i m_i)\bigr\}.
\]
Then
\begin{equation}\label{eq:boundary-repair}
\gk(G)\le
\left\lfloor
\frac{(k+1)N+2k\displaystyle\sum_{i\in J}N/m_i}{q}
\right\rfloor.
\end{equation}
\end{theorem}

\begin{proof}
Using coordinate representatives $0\le x_i<m_i$,
define the modular coloring
\[
c(x)=\sum_{i=1}^d i x_i\pmod q.
\]
For each $a\in\Z_q$, let
\[
D_a=\{x\in V(G):c(x)=a\},
\qquad
U_a=V(G)\setminus N_G[D_a].
\]
By Lemma~\ref{lem:repair},
\[
\gk(G)\le(k+1)|D_a|+k|U_a|
\]
for every $a\in\Z_q$.

For any vertex $x$, the colors
\[
c(x),\quad c(x)\pm1,\ldots,c(x)\pm d
\]
represent all $q$ residue classes modulo $q$.
These colors appear in $N_G[x]$ unless a neighbor
is missing at the endpoint of a path or a
wrap-around edge of an incompatible cycle
has a different color than expected.

Such a discrepancy can occur only when
$x_i\in\{0,m_i-1\}$ for some $i\in J$.
Each such coordinate can account for at most
one missing color. Consequently,
\[
|\Z_q\setminus c(N_G[x])|
\le
\sum_{i\in J}
\mathbf{1}_{\{x_i\in\{0,m_i-1\}\}}.
\]

Since $x\in U_a$ precisely when the color $a$
is absent from $N_G[x]$, double counting gives
\[
\begin{aligned}
\sum_{a\in\Z_q}|U_a|
&=\sum_{x\in V(G)}
  |\Z_q\setminus c(N_G[x])|\\
&\le \sum_{i\in J}\frac{2N}{m_i}.
\end{aligned}
\]
Moreover, the sets $D_a$, $a\in\Z_q$,
partition $V(G)$, so
\[
\sum_{a\in\Z_q}|D_a|=N.
\]

Averaging the bounds obtained from
Lemma~\ref{lem:repair}, we conclude that
\[
\begin{aligned}
\gk(G)
&\le \min_{a\in\Z_q}
   \bigl((k+1)|D_a|+k|U_a|\bigr)\\
&\le
\left\lfloor
\frac{(k+1)N+
2k\displaystyle\sum_{i\in J}N/m_i}{q}
\right\rfloor,
\end{aligned}
\]
as required.
\end{proof}

The argument also tolerates further edge deletions. If $H=G-S$
is a spanning subgraph with $|S|=s$, deleting one edge can remove
at most one residue from the closed-neighborhood color set at
each of its two endpoints. Thus the same proof gives
\begin{equation}\label{eq:boundary-plus-deletions}
\gamma_{[k]R}(H)\le
\left\lfloor\frac{(k+1)N+
2k\bigl(s+\sum_{i\in J}N/m_i\bigr)}{q}\right\rfloor.
\end{equation}

When there are no exceptional coordinates,
i.e., when $J=\varnothing$, the bound in
\eqref{eq:boundary-plus-deletions} has
correction term $\lfloor 2ks/q\rfloor$,
whereas Theorem~\ref{thm:torus-deletions}
provides the correction term
$k\lfloor 2s/q\rfloor$.
Writing $2s=qt+r$, where $0\le r<q$,
the difference between these terms is
$\lfloor kr/q\rfloor\le k-1$.
Thus, the former bound is at most $k-1$
larger than the latter. In particular,
the two bounds coincide when $k=1$.

For two factors the general estimate specializes to rectangular
and toroidal grids. Let $\varepsilon_5(t)=1$ if $5\nmid t$
and $\varepsilon_5(t)=0$ otherwise.

\begin{corollary}\label{cor:rectangle-and-torus}
For $m,n\ge3$ and $k\ge1$,
\begin{align}
\gamma_{[k]R}(P_m\square P_n)
 &\le \left\lfloor\frac{(k+1)mn+2k(m+n)}5\right\rfloor,
 \label{eq:rectangular-upper}\\
\gamma_{[k]R}(C_m\square C_n)
 &\le \left\lfloor
 \frac{(k+1)mn+2k\bigl(\varepsilon_5(m)n+
 \varepsilon_5(n)m\bigr)}5\right\rfloor.
 \label{eq:noncompatible-torus}
\end{align}
\end{corollary}
\begin{proof}
Apply Theorem~\ref{thm:boundary-repair} with $d=2$. Both
path factors belong to $J$. For the torus, the first (respectively,
second) coordinate belongs to $J$ precisely when $5\nmid m$
(respectively, $5\nmid n$).
\end{proof}

The toroidal bound~\eqref{eq:noncompatible-torus}
recovers the exact value
\[
\gk(C_{5a}\square C_{5b})=5ab(k+1)
\]
when both cycle lengths are divisible by five,
as established in Theorem~\ref{thm:exact-tori}.
For incompatible cycle lengths, it provides
explicit upper bounds.

We next compare our estimates with known results
for rectangular grids. Rao and Talon
\cite{RaoTalon2019} determined their exact Roman
domination numbers. For $k=1$ and $m,n\ge10$,
the bound~\eqref{eq:rectangular-upper} coincides
with their exact value, except when
$m\equiv n\equiv4\pmod5$. In this exceptional
case, our upper bound exceeds the exact value
by one.

For general $k$, we compare our bounds with
the elementary estimate
$\gk(G)\le(k+1)\gamma(G)$.
Consider rectangular grids whose dimensions
are both divisible by five. Substituting
$m=5a$ and $n=5b$ into
\eqref{eq:rectangular-upper} gives
\begin{equation}\label{eq:rectangular-5a5b}
\gk(P_{5a}\square P_{5b})
\le 5ab(k+1)+2k(a+b).
\end{equation}
For $a,b\ge4$, the known domination formula
\cite{Goncalves2011} yields
\[
\gamma(P_{5a}\square P_{5b})
=5ab+2(a+b)-4.
\]
Consequently, our bound improves the elementary
estimate by
\[
2(a+b)-4(k+1)
\]
whenever $a+b>2(k+1)$.
For example, taking $a=b=5$ and $k=3$
gives
\[
\gamma_{[3]R}(P_{25}\square P_{25})
\le 560,
\]
compared with $564$ obtained from
$4\gamma(P_{25}\square P_{25})$.

It is also useful to compare the toroidal
estimate with our earlier results for
cylindrical grids
\cite{BrezovnikZerovnikAxioms}.
For $k\ge2$, $n\ge4$, and $a\ge1$,
the earlier construction gives
\[
\gk(C_{5a}\square P_n)
\le a\bigl(n(k+1)+2k\bigr).
\]
Since $C_{5a}\square P_n$ is a spanning
subgraph of $C_{5a}\square C_n$,
Lemma~\ref{lem:monotonicity} shows that
this also provides an upper bound for
the corresponding torus. On the other hand,
\eqref{eq:noncompatible-torus} gives
\[
\gk(C_{5a}\square C_n)
\le a\bigl(n(k+1)+2k\varepsilon_5(n)\bigr).
\]
The two estimates for the torus coincide
when $5\nmid n$. When $5\mid n$, the
latter gives the exact value $an(k+1)$.

Finally, consider the toroidal family
$C_5\square C_{5t+3}$, where $t\ge1$.
By~\eqref{eq:noncompatible-torus},
\[
\gk(C_5\square C_{5t+3})
\le (k+1)(5t+3)+2k.
\]
Since
$\gamma(C_5\square C_{5t+3})=5t+5$
\cite{CaoYuanSohn2010}, this improves the
elementary upper bound $(k+1)\gamma$
by exactly two for every $k\ge1$.
For instance,
\[
\gamma_{[3]R}(C_5\square C_8)\le38,
\]
whereas $4\gamma(C_5\square C_8)=40$.

The preceding bounds also determine the asymptotic
$[k]$-Roman domination density of rectangular and
toroidal grids. In particular, both families have
the same limiting density as their dimensions
tend to infinity.

\begin{corollary}\label{cor:asymptotic-density}
For every fixed integer $k\ge1$,
\[
\lim_{\min\{m,n\}\to\infty}
\frac{\gk(P_m\square P_n)}{mn}
=
\lim_{\min\{m,n\}\to\infty}
\frac{\gk(C_m\square C_n)}{mn}
=\frac{k+1}{5}.
\]
\end{corollary}

\begin{proof}
By Corollaries~\ref{thm:spanning-lower-bound}
and~\ref{cor:rectangle-and-torus}, for
$G\in\{P_m\square P_n,C_m\square C_n\}$,
\[
\frac{k+1}{5}
\le \frac{\gk(G)}{mn}
\le \frac{k+1}{5}
+\frac{2k}{5}\left(\frac1m+\frac1n\right).
\]
The result follows immediately from the squeeze
theorem as $\min\{m,n\}\to\infty$.
\end{proof}

\section{Simple quotients and spanning-tree enumeration}\label{sec:quotients}

In Section~\ref{sec:codes-robust}, we showed that
an efficient dominating set in a connected regular
graph determines a spanning star forest that can
be extended to a spanning tree without changing
the $[k]$-Roman domination number. We now turn
to the enumeration of spanning trees containing
such a prescribed forest. By contracting its
stars, we obtain a smaller multigraph in which
parallel edges represent different ways of
connecting the original stars. This allows us
to express the number of these spanning trees
in terms of the spanning trees of the quotient.

\begin{proposition}\label{prop:quotient-lifting}
Let $G$ be a connected $r$-regular graph with an
efficient dominating set $D$, and let $E_D$ be the
set of all edges incident with $D$.
Let $Q$ be the simple quotient obtained by
contracting the stars of $(V(G),E_D)$, and let
$\mu(e)$ denote the multiplicity of each
edge $e\in E(Q)$.

Then the number of spanning trees of $G$
containing $E_D$ is
\begin{equation}\label{eq:weighted-lift}
\sum_{R\in\mathcal T(Q)}
\prod_{e\in E(R)}\mu(e),
\end{equation}
where $\mathcal T(Q)$ is the set of spanning
trees of $Q$. Every such tree preserves the
$[k]$-Roman domination number of $G$ for
all $k\ge1$.
\end{proposition}

\begin{proof}
The mandatory star edges form a forest with $t$ components.
A spanning tree containing them must use exactly $t-1$ edges
between distinct components. After contraction, these edges
form a spanning tree of the quotient. Conversely, a spanning
tree of $Q$, together with one of the $\mu(e)$ available original
edges for each quotient edge, lifts uniquely to such a tree of
$G$. Multiplying and summing the independent choices yields
\eqref{eq:weighted-lift}. The domination identity follows
from Proposition~\ref{prop:preserved-exact-values}.
\end{proof}

We now specialize to $T=C_{5a}\square C_{5b}$, $a,b\ge1$.
Fix the efficient dominating set
\[
D=\{(x,y)\in\Z_{5a}\times\Z_{5b}:x+2y\equiv0\pmod5\},
\]
and denote its simple quotient by $Q_{5a,5b}$. The quotient
has $5ab$ vertices, indexed by the centers in $D$. The next
result determines which centers are adjacent, and the multiplicity
of each quotient edge.

\begin{theorem}\label{thm:toroidal-quotient}
Let $a,b\ge1$. 
Two distinct vertices $c,c'\in D$ are adjacent
in $Q_{5a,5b}$ if and only if
\[
c'-c\in\{\pm(2,-1),\pm(1,2)\},
\]
where the differences are computed in
$\mathbb Z_{5a}\times\mathbb Z_{5b}$.
Consequently,
\[
Q_{5a,5b}\cong
\operatorname{Cay}(D,\{\pm(2,-1),\pm(1,2)\})
\]
is a connected $4$-regular Cayley graph.
Moreover, each edge of $Q_{5a,5b}$
corresponds to exactly three edges of $T$
joining the associated stars.
\end{theorem}

\begin{proof}
We identify the vertices of $Q_{5a,5b}$ with
centers in $D$ and describe their adjacency using
the original coordinates of $C_{5a}\square C_{5b}$.
Let $xy$ be an edge joining distinct stars centered
at $c,c'\in D$. As every vertex outside $D$
has a unique neighbor in $D$, the vertices
$c,x,y,c'$ form a path of length three in $T$.
We lift this path from
$\mathbb Z_{5a}\times\mathbb Z_{5b}$ to $\mathbb Z^2$,
following the same three unit steps without reducing
the coordinates modulo $5a$ and $5b$.
Since both centers belong to $D$, by
Proposition~\ref{prop:modular-code} their lifted
displacement $(h_1,h_2)$ satisfies
\[
h_1+2h_2\equiv0\pmod5.
\]
Moreover, $|h_1|+|h_2|\le3$, and this sum is odd.
The only possible displacements are
\[
\pm(2,-1),\qquad \pm(1,2).
\]

For each of these four displacements, the three
possible orders of the steps produce three distinct
edges between the corresponding stars: the first
internal vertex belongs to the star centered at $c$,
and the second to the star centered at $c'$.
Conversely, every edge between distinct stars
arises from such a three-step path. Thus each edge
of the simple quotient has multiplicity three.

Since $5a,5b\ge5$, the four neighboring centers
are distinct. Finally, the quotient is connected
because it is obtained by contracting a spanning
forest of the connected graph $T$.
\end{proof}

Combining Proposition~\ref{prop:quotient-lifting}
and Theorem~\ref{thm:toroidal-quotient},
we obtain the following enumeration and preservation result.

\begin{corollary}\label{cor:toroidal-lift-count}
Let $a,b\ge1$, and let $E_D$ be the star forest
associated with the efficient dominating set $D$
of $C_{5a}\square C_{5b}$. Then the number of
spanning trees containing $E_D$ is
\begin{equation}\label{eq:toroidal-lift-count}
\#\bigl\{F:\ F\text{ is a spanning tree of }
C_{5a}\square C_{5b},\
E_D\subseteq E(F)\bigr\}
=3^{5ab-1}\tau(Q_{5a,5b}).
\end{equation}
Here $\tau(Q_{5a,5b})$ denotes the number of spanning
trees of the simple quotient, as defined in Section~\ref{sec:preliminaries}.

Moreover, every such spanning tree $F$ satisfies
\[
\gk(F)=5ab(k+1)
\]
for all $k\ge1$.
\end{corollary}

\subsection{Algebraic structure of simple quotients}

Theorem~\ref{thm:toroidal-quotient} describes
$Q_{5a,5b}$ using the generators $u=(2,-1)$
and $v=(1,2)$ in the original coordinates
of the torus. We now use these generators
as coordinate directions, so that $u$ and $v$
correspond to $(1,0)$ and $(0,1)$, respectively.

\begin{theorem}\label{thm:quotient-lattice}
Let $a,b\ge1$ and let $Q_{5a,5b}$ be
the simple quotient of $C_{5a}\square C_{5b}$ defined
by the efficient dominating set $D=\{(x,y):x+2y\equiv0\pmod5\}$. Set
\[
M_{a,b}=\begin{pmatrix}2a&-b\\a&2b\end{pmatrix}.
\]
Then
\begin{equation}\label{eq:lattice-cayley}
Q_{5a,5b}\cong
\operatorname{Cay}\!\left(\Z^2/M_{a,b}\Z^2,
\{\pm(1,0),\pm(0,1)\}\right),
\end{equation}
where $M_{a,b}\Z^2$ denotes the integer lattice spanned by
the columns of $M_{a,b}$. Its underlying translation group has
invariant-factor decomposition
\begin{equation}\label{eq:smith-quotient}
\Z^2/M_{a,b}\Z^2\cong\Z_g\times\Z_{5ab/g} \,,
\end{equation}
where $g=\gcd(a,b)$. The natural translation group is cyclic precisely when $g=1$.
\end{theorem}
\begin{proof}
Write $u=(2,-1)$ and $v=(1,2)$ for the center displacements
of Theorem~\ref{thm:toroidal-quotient}. Their integer matrix is
$A=\left(\begin{smallmatrix}2&1\\-1&2\end{smallmatrix}\right)$,
with $\det A=5$. The homomorphism
\[
\Z^2\longrightarrow D,\qquad(i,j)\longmapsto iu+jv
\pmod{(5a,5b)}
\]
has kernel
\[
A^{-1}\begin{pmatrix}5a&0\\0&5b\end{pmatrix}\Z^2
=M_{a,b}\Z^2.
\]
Thus its image has order $|\det M_{a,b}|=5ab=|D|$,
so the map is onto. The steps $u,v$ become the standard
coordinate generators, proving~\eqref{eq:lattice-cayley}.
The greatest common divisor of the four entries of $M_{a,b}$
is $g$, while its determinant is $5ab$; the Smith normal
form of a nonsingular $2\times2$ integer matrix therefore has
diagonal entries $g$ and $5ab/g$, giving~\eqref{eq:smith-quotient}.
\end{proof}

A circulant graph is a Cayley graph on a cyclic group.
The preceding result therefore yields the following
infinite family of circulant quotients.
\begin{corollary}\label{cor:coprime-circulants}
If $a,b\ge1$ and $\gcd(a,b)=1$, then
\begin{equation}\label{eq:circulant-corollary}
Q_{5a,5b}\cong C_{5ab}(1,s)
\end{equation}
for a suitable integer $s$.
\end{corollary}
\begin{proof}
Theorem~\ref{thm:quotient-lattice} shows that the translation
group is cyclic of order $5ab$. More explicitly, if $a$ is odd,
$u=(2,-1)$ has order $\operatorname{lcm}(5a,5b)=5ab$,
whereas if $a$ is even, then $b$ is odd and $v=(1,2)$
has that order. Indexing the centers in $D$ by integer multiples of the
corresponding generator turns one of the two steps into $\pm1$
and the other into $\pm s$. This gives the required circulant
presentation.
\end{proof}

The following example illustrates how the circulant
representation can be determined explicitly.

\begin{example}
Take $a=4$ and $b=9$, two coprime composite
integers. By Theorem~\ref{thm:toroidal-quotient},
the quotient $Q_{20,45}$ is the Cayley graph
on $D$ with generators $u=(2,-1)$ and
$v=(1,2)$, where the coordinates are taken
modulo $20$ and $45$, respectively.

Since
\[
\operatorname{ord}(v)
=\operatorname{lcm}(20,45)=180=|D|,
\]
the element $v$ generates $D$. We may therefore
identify $D$ with $\mathbb Z_{180}$ so that
$v$ corresponds to $1$.

To determine the step corresponding to $u$,
we seek an integer $s$ such that $u=sv$.
This is equivalent to
\[
s\equiv2\pmod{20},
\qquad
2s\equiv-1\pmod{45}.
\]
These congruences are satisfied by $s=22$, since
\[
22v=(22,44)\equiv(2,-1)=u
\]
in $\mathbb Z_{20}\times\mathbb Z_{45}$.
Consequently,
\[
Q_{20,45}\cong C_{180}(1,22).
\]
\end{example}

\subsection{Fibonacci enumeration for \texorpdfstring{$C_5\square C_{5b}$}{C5 x C5b}}
The general lifting formula~\eqref{eq:toroidal-lift-count} expresses
the number of protected spanning trees through the tree number of the
simple quotient. In the family $C_5\square C_{5b}$, this quotient is
the square of a cycle, and the known Fibonacci identity provides a
closed formula.

\begin{corollary}\label{cor:fibonacci-lifts}
Let $b,k\ge1$, and let $F_n$ denote the
$n$-th Fibonacci number. Then
$C_5\square C_{5b}$ has exactly
\[
3^{5b-1}(5b)F_{5b}^{\,2}
\]
spanning trees containing the star forest
$E_D$ associated with the fixed efficient
dominating set $D$. Each such tree has
$[k]$-Roman domination number $5b(k+1)$.
\end{corollary}

\begin{proof}
The centers $d_j=(-2j,j)$, $j\in\Z_{5b}$, identify the
quotient with the square of the cycle $C_{5b}$. Apply the known
identity $\tau(C_N(1,2))=NF_N^2$ for $N\ge5$
\cite{Baron1985} and formula~\eqref{eq:toroidal-lift-count}.
\end{proof}

The smallest toroidal case illustrates the
enumeration formula and shows how different
efficient dominating sets give rise to
disjoint families of spanning trees.

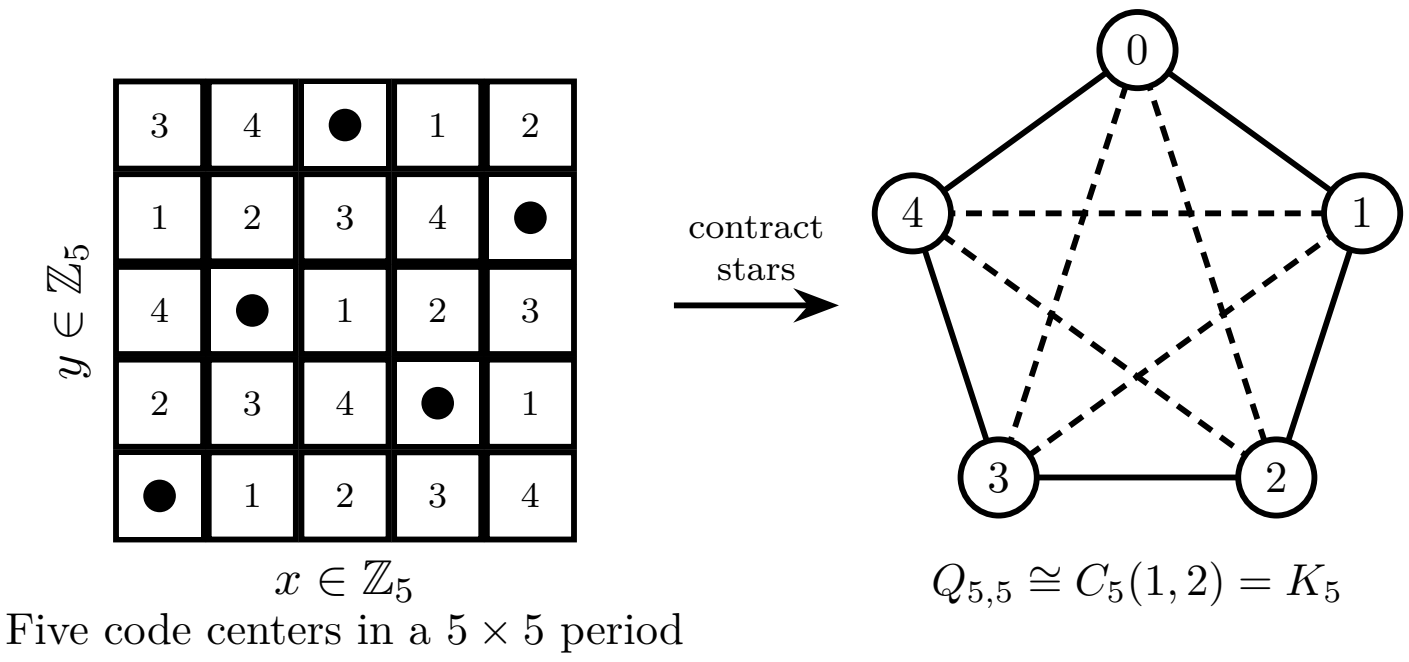
\begin{figure}[!htbp]
\centering
\begin{tikzpicture}[line width=1.1pt,font=\small,scale=0.84,transform shape]
  \begin{scope}[x=.73cm,y=.73cm]
    \foreach \x in {0,...,4} {
      \foreach \y in {0,...,4} {
        \pgfmathtruncatemacro{\rr}{mod(\x+2*\y,5)}
        \draw[black,line width=1.1pt] (\x-.47,\y-.47) rectangle (\x+.47,\y+.47);
        \ifnum\rr=0
          \fill[white] (\x-.44,\y-.44) rectangle (\x+.44,\y+.44);
          \node[circle,fill=black,minimum size=7.3pt,inner sep=0pt] at (\x,\y) {};
        \else
          \node[font=\scriptsize,text=black] at (\x,\y) {\rr};
        \fi
      }
    }
    \node[font=\small] at (2,-.92) {$x\in\mathbb Z_5$};
    \node[rotate=90,font=\small] at (-.98,2) {$y\in\mathbb Z_5$};
    \node[font=\footnotesize,text=black,align=center] at (2,-1.48) {Five code centers in a $5\times5$ period};
  \end{scope}
  \draw[-{Stealth[length=3mm]},line width=1.1pt,black] (4.05,1.5) -- (5.35,1.5);
  \node[font=\scriptsize,align=center,black] at (4.70,1.95) {contract\\stars};
  \begin{scope}[shift={(7.70,1.65)}]
    \foreach \i in {0,...,4} {
      \pgfmathsetmacro{\ang}{90-72*\i}
      \coordinate (v\i) at ({1.86*cos(\ang)},{1.86*sin(\ang)});
    }
    \foreach \i in {0,...,4} {
      \pgfmathtruncatemacro{\j}{mod(\i+1,5)}
      \draw[line width=1.1pt,black] (v\i)--(v\j);
      \pgfmathtruncatemacro{\j}{mod(\i+2,5)}
      \draw[line width=1.1pt,black,densely dashed] (v\i)--(v\j);
    }
    \foreach \i in {0,...,4} {
      \node[circle,draw=black,line width=1.1pt,fill=white,minimum size=6mm,inner sep=0pt,font=\footnotesize] at (v\i) {$\i$};
    }
    \node[font=\footnotesize,align=center] at (0,-2.35) {$Q_{5,5}\cong C_5(1,2)=K_5$};
  \end{scope}
\end{tikzpicture}
\caption{The modular code $D$ in $C_5\square C_5$ (left) and its
quotient $Q_{5,5}\cong K_5$ (right). Opposite sides of the torus
are identified; each quotient edge represents three edges between stars.
Solid and dashed edges indicate steps $\pm1$ and $\pm2$, respectively.}
\label{fig:modular-code-and-quotient}
\end{figure}

\begin{example}
For $a=b=1$, the quotient $Q_{5,5}$ is
isomorphic to $K_5$, as illustrated in
Figure~\ref{fig:modular-code-and-quotient}.
Since $F_5=5$, Corollary~\ref{cor:fibonacci-lifts}
gives exactly
\[
3^4\cdot5\cdot F_5^2=10\,125
\]
spanning trees of $C_5\square C_5$ containing
the star forest associated with a fixed
efficient dominating set $D$.

The five modular classes are translates of one another,
so each gives the same number of spanning trees.
Together they yield $50\,625$ distinct trees. Indeed, each
associated star forest has $20$ edges, and any
two share exactly five edges, one incident with
each center of the first class. Their union thus
has $20+20-5=35$ edges, whereas a spanning tree
of $C_5\square C_5$ has only $24$ edges.
\end{example}

\section{Concluding remarks}\label{sec:conclusion}

Efficient dominating sets provide exact
$[k]$-Roman domination values and a mechanism
for preserving them in spanning subgraphs.
A fixed protected star forest allows many
edges to be deleted without changing the
domination number, while a partition into
efficient dominating sets yields quantitative
stability under arbitrary edge deletions.
This principle applies to compatible
multidimensional tori and Hamming graphs.
We also establish an efficient-domination criterion
for four-dimensional tori with arbitrary, possibly different,
cycle lengths, building on the earlier work on perfect Lee codes.
For products of paths and cycles without
the required modular compatibility, local
repair arguments provide explicit upper bounds.

For two-dimensional tori
$C_{5a}\square C_{5b}$, contracting a
protected star forest produces a
$4$-regular abelian Cayley graph with
constant edge multiplicity three.
Its lattice description and invariant
factors reveal a family of circulant
quotients, and the number of spanning
trees containing the prescribed star
forest is exactly
$3^{5ab-1}\tau(Q_{5a,5b})$.
When $a=1$, the quotient is the square
of a cycle, yielding an explicit formula
involving Fibonacci numbers.

Several questions arise from these results.
One is to obtain simpler explicit formulas
for $\tau(Q_{5a,5b})$ for arbitrary $a,b$,
extending the Fibonacci expression beyond
the family $Q_{5,5b}$. Another is to
investigate the structure and spanning-tree
enumeration of star quotients arising
from efficient dominating sets in
higher-dimensional tori and from perfect
codes in Hamming graphs. It would also
be interesting to characterize all
spanning trees that preserve the optimal
$[k]$-Roman domination number, since
the families counted here need not
exhaust them, and to determine how many
such trees are nonisomorphic.

Further questions concern the stability
of domination under edge deletions.
In particular, the exact minimum number
of edges whose deletion increases the
$[k]$-Roman domination number remains
worth investigating for the graph
families considered here. For toroidal
products that do not satisfy the modular
compatibility conditions, a natural
direction is to determine exact
$[k]$-Roman domination values for
$C_{5a}\square C_n$ when $5\nmid n$.
Understanding the corresponding correction
terms and their dependence on the cycle
lengths could provide a broader picture
of domination in Cartesian products.

The four-dimensional characterization in
Theorem~\ref{thm:four-dimensional-characterization}
also raises a broader question: does every torus
admitting an efficient dominating set admit one
arising from a homomorphism onto an abelian group
of order $2d+1$, as in
Proposition~\ref{prop:abelian-code}?

\section*{Funding}
The first author acknowledges financial support
from the Slovenian Research and Innovation Agency
(ARIS) through research programme P1-0297
and research project J1-70016.
The second author was partially supported by ARIS
through the annual work programme of Rudolfovo,
research programme P2-0248, and research project
L1-60136, as well as by the Horizon Europe project
Quantum Excellence Centre for Quantum-Enhanced
Applications (QEC4QEA).

\section*{Declaration of competing interest}
The authors declare that they have no known competing financial
interests or personal relationships that could have appeared to
influence the work reported in this paper.

\section*{Data availability}
No external data were used in this research.

\end{document}